\documentclass[11pt,a4paper,leqno]{amsart}

\usepackage[latin1]{inputenc}
\usepackage[T1]{fontenc}
\usepackage{amsfonts}
\usepackage{amsmath}
\usepackage{amssymb}
\usepackage{eurosym}
\usepackage{mathrsfs}
\usepackage{palatino}
\usepackage{color}
\usepackage{xcolor}
\usepackage{esint}
\usepackage[
    colorlinks=true,
    linkcolor=blue,
    citecolor=blue,
    urlcolor=blue
]{hyperref}

\newcommand{\R}{\mathbb{R}}

\newcommand{\Z}{\mathbb{Z}}

\numberwithin{equation}{section}

\newcommand{\dist}[0]{\operatorname{dist}}

\newcommand{\eps}[0]{\varepsilon}

\swapnumbers
\theoremstyle{plain}
\newtheorem{thm}[equation]{Theorem}
\newtheorem{lem}[equation]{Lemma}
\newtheorem{prop}[equation]{Proposition}
\newtheorem{cor}[equation]{Corollary}

\theoremstyle{definition}

\theoremstyle{remark}
\newtheorem{rem}[equation]{Remark}

\newcommand{\ind}{\mathbf{1}}
\newcommand{\Kcal}{\mathcal{K}}
\newcommand{\Llog}{\mathcal{L}}
\newcommand{\Du}{\mathfrak{D}^{u}}
\newcommand{\Dv}{\mathfrak{D}^{v}}
\newcommand{\Hp}{\mathcal{N}_{p}}
\newcommand{\mean}[2]{\langle #1\rangle_{#2}}

\title{Sharp logarithmic thresholds in two-weight quotient estimates}

\author{Yuhao Wu}
\address{Center for Applied Mathematics, Tianjin University, Weijin Road 92, 300072 Tianjin, China}
\email{yuhao\_wu@tju.edu.cn}
\makeatletter
\@namedef{subjclassname@2020}{\textup{2020} Mathematics Subject Classification}
\makeatother
\begin{document}
\allowdisplaybreaks
\begin{abstract}
We disprove a conjecture of Li concerning two-weight estimates
for positive sparse operators in terms of quotients of local
Lebesgue and Orlicz norms. More precisely, for every
$1<p<\infty$, we construct counterexamples for the Hilbert
transform showing that the logarithmic exponents $1/p'$ and
$1/p$ in Li's sufficient estimate are separately sharp away
from the endpoints. If either exponent falls below its critical
value, the estimate fails regardless of the size of the other.
The construction is based on the Reguera--Thiele weights and
a moment estimate uniform in the truncation depth.
The counterexamples extend to each Riesz transform in higher
dimensions and can be realized by bounded, strictly positive
weights with bounded reciprocals.
\end{abstract}
\maketitle

\section{Introduction and main results}

The two-weight problem for the Hilbert transform has its roots
in the classical $A_p$ theory. Hunt, Muckenhoupt and
Wheeden~\cite{HMW73} showed that for $1<p<\infty$ the Hilbert
transform $H$ is bounded on $L^p(w)$ precisely when $w\in A_p$.
Thus $H$ and the Hardy--Littlewood maximal operator $M$ are
bounded on exactly the same weighted $L^p$ spaces.

For the two-weight inequality
$\|H(fu)\|_{L^p(v)}\lesssim\|f\|_{L^p(u)}$, the analogue of
the $A_p$ condition is
\[
 \sup_I \mean{u}{I}^{1/p'}\mean{v}{I}^{1/p}<\infty,
 \qquad
 \mean{f}{I}=\frac{1}{|I|}\int_I f,\quad p'=\frac{p}{p-1}.
\]
The condition is necessary but no longer sufficient. Indeed, Reguera and
Scurry~\cite{RS13} showed that even the two-weight bounds for
$M$ in both directions do not imply the corresponding bound for $H$.

One way to strengthen the two-weight $A_p$ condition is to
replace the local $L^{p'}$ norm of $u^{1/p'}$ by a suitable
Orlicz norm, as in the work of P\'erez~\cite{Perez95} on the
maximal operator. For Calder\'on--Zygmund operators, Cruz-Uribe
and P\'erez~\cite{CP02} conjectured, and Lerner~\cite{MR3127380}
proved, that it suffices to bump both factors in the same
supremum. The separated bump problem asks whether one can
instead take two suprema, bumping only one factor in each.
Cruz-Uribe, Reznikov and Volberg~\cite{MR3167497} proved this
for logarithmic bumps. Lacey~\cite{MR3532130} treated more
general Young functions under an additional integrability
hypothesis.

Treil and Volberg~\cite{MR3539383} introduced entropy bumps,
which measure the concentration of $u$ on $I$ through the
ratio $u(I)^{-1}\int_I M(u\ind_I)$ for $u(I)>0$.
Lacey and Spencer~\cite{MR3357767} obtained entropy bounds for
$1<p<\infty$, and Zhou~\cite{Zhou26} recently derived separated
Orlicz bump estimates in $L^2$ from a separated entropy bound.

For a fixed positive dyadic operator, two-weight boundedness
can be characterized by testing conditions (see \cite{MR3554405}).
In applications of sparse domination~\cite{MR3127380,MR3484688},
one seeks bounds in terms of the weights alone, uniform in the
sparse family.

Li~\cite[Conjecture~5.1]{MR3591468} proposed a strengthening
of the separated bump conjecture. To explain it, let $A\in B_p$
and let $\bar A$ be the complementary Young function. For
$u(I)>0$ we have
\[
 \mean{u}{I}^{1/p'}
 \lesssim_A \frac{\mean{u}{I}}{\|u^{1/p}\|_{A,I}}
 \le 2\|u^{1/p'}\|_{\bar A,I}.
\]
The first inequality follows from $A(t)\lesssim_A t^p$ for
$t\ge1$, and the second from the generalized H\"older inequality.
Li asked whether one could replace the Orlicz norm on the right
by the quotient in the middle and make the analogous replacement
in the dual term. He proved such an estimate with an additional
factor in each term (see \cite[\S5]{MR3591468} and
\cite[\S5]{Lerner22}). Zhou's separated bump estimates~\cite{Zhou26} involve Orlicz
norms, whereas we show that the corresponding estimate with
Li's local quotients fails even for $p=2$.

Li also observed that his conjecture implies a one-supremum
bound with the exponential $A_\infty$ characteristic
\cite[\S5]{MR3591468}. For the Fujii--Wilson characteristic,
Cen~\cite{Cen26} recently disproved the one-supremum conjecture
of Hyt\"onen and Lacey~\cite{HL12} in the form stated by
Lerner and Moen~\cite{LM13}.
Cen's one-weight estimate involves a logarithm of the global
$A_p$ characteristic, whereas in Li's two-weight estimate the
logarithms act separately on the two local Orlicz quotients
before the suprema are taken.

We disprove Li's conjecture by constructing counterexamples
for the Hilbert transform. Our main result is that the two
logarithmic exponents $1/p'$ and $1/p$ in Li's sufficient
estimate are separately sharp away from the endpoints.
If either power falls below its critical value, the estimate
fails no matter how large the other power is. The examples work
for every $1<p<\infty$ and extend to each Riesz transform in
higher dimensions.

We write $\Llog(t)=\log(e+t)$ for $t\ge0$ and denote by
$\|f\|_{A,I}$ the Luxemburg norm with respect to $dx/|I|$ on $I$.
The definition of $B_p$ is recalled in Section~\ref{sec:prelim}.
All suprema below are over bounded intervals of positive length.

For nonnegative densities $u,v$, normalized Young functions
$A\in B_p$, $B\in B_{p'}$, and numbers $\beta,\gamma\ge0$, define
\begin{align}
 \rho_{A,p}(u,I)
 &=
 \frac{\mean{u}{I}^{1/p}}{\|u^{1/p}\|_{A,I}},
 \qquad
 \rho_{B,p'}(v,I)
 =
 \frac{\mean{v}{I}^{1/p'}}{\|v^{1/p'}\|_{B,I}},
 \label{eq:rho-def}\\
 \Du_{p,A,\beta}(u,v)
 &=
 \sup_I
 \frac{\mean{u}{I}\mean{v}{I}^{1/p}}
 {\|u^{1/p}\|_{A,I}}
 \Llog\bigl(\rho_{A,p}(u,I)\bigr)^\beta,
 \label{eq:du-def}\\
 \Dv_{p,B,\gamma}(u,v)
 &=
 \sup_I
 \frac{\mean{v}{I}\mean{u}{I}^{1/p'}}
 {\|v^{1/p'}\|_{B,I}}
 \Llog\bigl(\rho_{B,p'}(v,I)\bigr)^\gamma.
 \label{eq:dv-def}
\end{align}
If $u(I)=0$, we set $\rho_{A,p}(u,I)=0$ and define the
corresponding expression inside the supremum in \eqref{eq:du-def} to be zero.
We use the analogous convention in \eqref{eq:dv-def} when $v(I)=0$.
The same convention will be used for cubes.
We write
\[
 \Hp(u,v)
 =
 \|H(\,\cdot\,u)\|_{L^p(u)\to L^p(v)}.
\]
The normalization of $H$ is specified in Section~\ref{sec:prelim}.

By sparse domination, Li's conjecture would imply
\[
 \Hp(u,v)\lesssim_{p,A,B}
 \Du_{p,A,0}(u,v)+\Dv_{p,B,0}(u,v).
\]
With $p_0=1$ and $q_0=\infty$, Li's sufficient estimate
\cite[\S5]{MR3591468} gives
\begin{equation}\label{eq:li-upper}
 \Hp(u,v)
 \lesssim_{p,A,B,\beta,\gamma}
 \Du_{p,A,\beta}(u,v)+\Dv_{p,B,\gamma}(u,v)
 \quad\text{if}\quad
 \beta>\frac1{p'},\qquad \gamma>\frac1p.
\end{equation}
This holds for every normalized $A\in B_p$ and $B\in B_{p'}$.
The restrictions on $\beta$ and $\gamma$ come from the two
integrability conditions in Theorem~\ref{thm:Li}.

The next theorem shows that each restriction is sharp up to
equality. In part~(i) the operator norm grows at least linearly
in $k$, while the first characteristic is $o(k)$ and the second
remains bounded. Thus the ratio of the operator norm to the sum
of the two characteristics tends to infinity. The Young functions
are fixed throughout the sequence, and each weight is bounded
above and bounded away from zero, with bounds that may depend
on $k$.

\begin{thm}\label{thm:main}
Let $1<p<\infty$ and $\beta,\gamma\ge0$.
\begin{itemize}
\item[(i)]
Suppose $\beta<1/p'$ and choose $1<\alpha<p(1-\beta)$.
There are fixed normalized Young functions
$A\in B_p$ and $B\in B_{p'}$ satisfying
\begin{equation}\label{eq:young-main}
 A(t)\asymp\frac{t^p}{\Llog(t)^\alpha},
 \qquad
 B(t)\asymp\frac{t^{p'}}{\Llog(t)^\alpha},
\end{equation}
and a sequence of strictly positive weight pairs $(U_k,V_k)$,
indexed by all sufficiently large integers $k$, such that
$U_k,V_k,U_k^{-1},V_k^{-1}\in L^\infty(\R)$ and
\begin{equation}\label{eq:main-bounds}
 \Hp(U_k,V_k)\gtrsim_p k,\qquad
 \Du_{p,A,\beta}(U_k,V_k)\lesssim k^{\alpha/p+\beta},
 \qquad
 \Dv_{p,B,\gamma}(U_k,V_k)\lesssim1.
\end{equation}
The constants in the last two bounds may depend on
$p,\alpha,\beta,\gamma$, but not on $k$.

\item[(ii)]
If $\gamma<1/p$, the analogous conclusion holds with the roles reversed:
for fixed $1<\alpha<p'(1-\gamma)$ and Young functions as in
\eqref{eq:young-main}, one can arrange
\begin{equation}\label{eq:dual-bounds}
 \Hp(U_k,V_k)\gtrsim_p k,\qquad
 \Du_{p,A,\beta}(U_k,V_k)\lesssim1,
 \qquad
 \Dv_{p,B,\gamma}(U_k,V_k)\lesssim k^{\alpha/p'+\gamma}.
\end{equation}
\end{itemize}
Consequently, if $\beta<1/p'$ or $\gamma<1/p$, there are
fixed normalized $A\in B_p$ and $B\in B_{p'}$ for which
\eqref{eq:li-upper} fails with any constant independent
of the weights.
The $L^\infty$ bounds for the weights and their reciprocals
may depend on $k$.
\end{thm}

The inequality $\beta<1/p'$ is precisely what permits a choice
of $\alpha>1$ with $\alpha/p+\beta<1$ in \eqref{eq:main-bounds}.
Part~(ii) follows by duality. When $\beta=\gamma$, the common
critical exponent is therefore $\max\{1/p,1/p'\}$. Our argument
leaves open the cases $\beta\ge1/p'$ and $\gamma\ge1/p$ in which
at least one equality holds.

We next state the higher-dimensional extension. Let $d\ge2$ and
$1\le j\le d$. The normalized $j$th Riesz transform is
\begin{equation}\label{eq:Riesz-def}
 R_j f(x)=c_d\operatorname{p.v.}\int_{\R^d}
 \frac{x_j-y_j}{|x-y|^{d+1}}f(y)\,dy,
 \qquad c_d=\frac{\Gamma((d+1)/2)}{\pi^{(d+1)/2}}.
\end{equation}
Here the principal value uses Euclidean balls. Put
\[
 \mathcal N_{p,j}^{(d)}(U,V)
 =\|R_j(\,\cdot\,U)\|_{L^p(\R^d,U\,dx)\to L^p(\R^d,V\,dx)}.
\]
For weights on $\R^d$, we use the same notation
$\rho_{A,p}$, $\rho_{B,p'}$, $\Du_{p,A,\beta}$,
and $\Dv_{p,B,\gamma}$, with intervals replaced
by axis-parallel cubes. Averages and Luxemburg norms
are taken with respect to the normalized measure $dx/|Q|$.

\begin{thm}[Riesz transforms in higher dimensions]\label{thm:riesz}
Let $d\ge2$, $1\le j\le d$, $1<p<\infty$, and $\beta,\gamma\ge0$.
\begin{itemize}
\item[(i)] If $\beta<1/p'$, fix $1<\alpha<p(1-\beta)$.
There are fixed normalized $A\in B_p$, $B\in B_{p'}$ as in
\eqref{eq:young-main} and weight pairs $(\widetilde U_k,\widetilde V_k)$
on $\R^d$, each bounded and strictly positive with bounded reciprocals,
such that
\begin{equation}\label{eq:riesz-forward}
\begin{aligned}
 \mathcal N_{p,j}^{(d)}(\widetilde U_k,\widetilde V_k)\gtrsim_p k,\qquad
 \Du_{p,A,\beta}(\widetilde U_k,\widetilde V_k)
 \lesssim k^{\alpha/p+\beta},\qquad
 \Dv_{p,B,\gamma}(\widetilde U_k,\widetilde V_k)\lesssim1.
\end{aligned}
\end{equation}
\item[(ii)] If $\gamma<1/p$, fix $1<\alpha<p'(1-\gamma)$.
For fixed Young functions with the same growth, one can instead arrange
\begin{equation} \label{eq:riesz-reverse}
\begin{aligned}
 \mathcal N_{p,j}^{(d)}(\widetilde U_k,\widetilde V_k)\gtrsim_p k,\qquad
 \Du_{p,A,\beta}(\widetilde U_k,\widetilde V_k)\lesssim1, \qquad
 \Dv_{p,B,\gamma}(\widetilde U_k,\widetilde V_k)
 \lesssim k^{\alpha/p'+\gamma}.
\end{aligned}  
\end{equation}

\end{itemize}
In each case one may take the coordinate lifts of the corresponding
one-dimensional weights from Theorem~\ref{thm:main}:
\begin{equation}\label{eq:cylinder-main}
 \widetilde U_k(x)=U_k(x_j),\qquad
 \widetilde V_k(x)=V_k(x_j).
\end{equation}
All constants are independent of $k$. Consequently, if either
$\beta<1/p'$ or $\gamma<1/p$, no weight-independent estimate
\begin{equation}\label{eq:riesz-target}
 \mathcal N_{p,j}^{(d)}(U,V)
 \lesssim_{d,p,A,B,\beta,\gamma}
 \Du_{p,A,\beta}(U,V)+\Dv_{p,B,\gamma}(U,V)
\end{equation}
can hold uniformly over weight pairs for the fixed Young functions
$A,B$ supplied by the corresponding part of the theorem.
\end{thm}

The coordinate lifts in \eqref{eq:cylinder-main} preserve both
quotient characteristics. Lemma~\ref{lem:riesz-transfer}
gives
\[
 \mathcal N_{p,j}^{(d)}(\widetilde U_k,\widetilde V_k)
 \ge \frac1\pi\Hp(U_k,V_k).
\]
This reduces Theorem~\ref{thm:riesz} to Theorem~\ref{thm:main}.
Sparse domination then rules out the corresponding uniform
bounds for positive sparse forms (see
Corollary~\ref{cor:sparse-failure} and Section~\ref{sec:riesz}).

Our construction starts with the weights of Reguera and
Thiele~\cite{MR2923171}. Kakaroumpas~\cite{MR4402654} used these
weights to show that uniform two-weight $L^2$ bounds for sparse
square functions in both directions need not imply the corresponding
bound for $H$. The lower bound for $H$ comes from a harmonic sum
over $3^{k-1}$ adjacent intervals. To bound the quotients we
must also consider intervals that cut through this collection
at either end. Proposition~\ref{prop:all-interval} gives a moment
estimate valid on every interval, uniformly in the truncation
depth. We can therefore retain enough generations to preserve
the lower bound for $H$ without losing control of either
quotient. A small positive perturbation then makes both weights
bounded away from zero.

Section~\ref{sec:prelim} contains the preliminaries. In
Section~\ref{sec:weights} we construct the weights and prove the
moment estimate. Section~\ref{sec:proof} gives the two quotient
bounds and completes the proof of Theorem~\ref{thm:main}.
In Section~\ref{sec:riesz} we pass to the Riesz transforms.

\section{Preliminaries}\label{sec:prelim}
Throughout the paper, $C$ denotes a positive constant whose value
may change from line to line. We write $X\lesssim Y$ if $X\le CY$,
and $X\asymp Y$ if both $X\lesssim Y$ and $Y\lesssim X$ hold.
Subscripts indicate the parameters on which the implicit constants
depend. Unless otherwise stated, these constants are independent
of $k$ and $N$.
For a measurable set $E$, let $|E|$ denote its Lebesgue measure
and $\ind_E$ its indicator function.
For a nonnegative locally integrable function $w$, write
$w(E)=\int_E w(x)\,dx$.
For $1<q<\infty$, let $q'=q/(q-1)$.
All intervals are bounded and have positive length, and their
endpoints do not affect any of the integrals below.

\subsection{Operators, norms and duality}
We use the Hilbert transform without the factor $1/\pi$:
\begin{equation}\label{eq:H-def}
 Hf(x)=\operatorname{p.v.}\int_\R\frac{f(y)}{x-y}\,dy.
\end{equation}
Weighted spaces are given by $\|f\|_{L^p(u)}=(\int|f|^pu)^{1/p}$. If a density vanishes, 
functions are identified modulo its measure and $H(\,\cdot\,u)$ is defined through the product $fu$.

For bounded strictly positive densities $U,V$ with bounded
reciprocals, weighted duality and the identity $H^*=-H$ give
\begin{equation}\label{eq:duality}
 \mathcal N_p(U,V)=\mathcal N_{p'}(V,U).
\end{equation}
Moreover, interchanging $(p,A,\beta,U)$ and $(p',B,\gamma,V)$
interchanges the two characteristics
in \eqref{eq:du-def}--\eqref{eq:dv-def}.

\subsection{Young functions and auxiliary estimates}
A Young function is a continuous increasing convex function $A:[0,\infty)\to[0,\infty)$ 
with $A(0)=0$ and $A(t)/t\to\infty$. We normalize the functions used below by $A(1)=1$. Define
\[
 \|f\|_{A,I}=\inf\left\{\lambda>0:
 \frac1{|I|}\int_I A(|f|/\lambda)\le1\right\},\qquad
 A\in B_q\ \Longleftrightarrow\ \int_1^\infty\frac{A(t)}{t^q}\frac{dt}{t}<\infty.
\]
Monotonicity and Jensen's inequality imply
\begin{equation}\label{eq:norm-basic}
 |f|\le|g|\Rightarrow\|f\|_{A,I}\le\|g\|_{A,I},\qquad
 \|f\|_{A,I}\ge\mean{|f|}{I},\qquad \|c\|_{A,I}=|c|.
\end{equation}
Indeed, Jensen's inequality gives
$
 A\bigl(\langle |f|\rangle_I/\lambda\bigr)
 \le \langle A(|f|/\lambda)\rangle_I,
$
so every admissible $\lambda$ is at least
$\langle |f|\rangle_I$.

\begin{lem}\label{lem:young}
Let $q>1$ and $\alpha>1$. The function
\begin{equation}\label{eq:explicit-young}
 A_{q,\alpha}(t)=c_{q,\alpha}\int_0^t
 (t-s)\frac{s^{q-2}}{\Llog(s)^\alpha}\,ds,
 \qquad A_{q,\alpha}(1)=1,
\end{equation}
is a Young function in $B_q$ and satisfies
\begin{equation}\label{eq:young-growth}
 A_{q,\alpha}(t)\asymp_{q,\alpha}\frac{t^q}{\Llog(t)^\alpha}\quad(t\ge0).
\end{equation}
It also satisfies
\begin{equation}\label{eq:inverse}
 s[A_{q,\alpha}^{-1}(1/s)]^q
 \lesssim_{q,\alpha}[\log(e+1/s)]^\alpha,\qquad 0<s\le1.
\end{equation}
For each $1<a<q$, uniformly in $I$,
\begin{equation}\label{eq:embedding}
 \|f\|_{A_{q,\alpha},I}\gtrsim_{q,\alpha,a}
 \left(\mean{|f|^a}{I}\right)^{1/a}.
\end{equation}
\end{lem}
\begin{proof}
Write $A=A_{q,\alpha}$ and $c=c_{q,\alpha}$.
Since $q>1$, the normalization constant $c$ is positive and finite.
For $t>0$,
\[
 A'(t)
 =c\int_0^t\frac{s^{q-2}}{\Llog(s)^\alpha}\,ds>0,
 \qquad
 A''(t)=c\frac{t^{q-2}}{\Llog(t)^\alpha}>0.
\]
Also, $A(0)=0$ and
\[
 0\le A(t)\le\frac{c}{q(q-1)}t^q,
\]
so $A$ is continuous at zero.
Thus $A$ is continuous, increasing and convex on $[0,\infty)$.

Since $\Llog(s)\le\Llog(t)$ for $0\le s\le t$,
\[
 A(t)\ge
 \frac{c}{\Llog(t)^\alpha}
 \int_0^t(t-s)s^{q-2}\,ds
 =
 \frac{c}{q(q-1)}\frac{t^q}{\Llog(t)^\alpha}.
\]
For the upper bound, the case $0\le t\le4$ follows
from $\Llog(s)\asymp1$ on $[0,t]$.
For $t\ge4$, split at $\sqrt t$ and use
$\Llog(s)\ge\frac12\Llog(t)$ on $[\sqrt t,t]$ to get
\begin{align*}
 A(t)
 &\lesssim_{q,\alpha}
 t\int_0^{\sqrt t}s^{q-2}\,ds
 +\frac1{\Llog(t)^\alpha}
  \int_{\sqrt t}^t(t-s)s^{q-2}\,ds\\
 &\lesssim_{q,\alpha}
 t^{(q+1)/2}+\frac{t^q}{\Llog(t)^\alpha}
 \lesssim_{q,\alpha}\frac{t^q}{\Llog(t)^\alpha}.
\end{align*}
The last inequality uses $q>1$, so that
$t^{-(q-1)/2}\Llog(t)^\alpha$ is bounded.
This proves \eqref{eq:young-growth}.

In particular, $A(t)/t\to\infty$, so $A$ is a Young
function. Moreover,
\[
 \int_1^\infty\frac{A(t)}{t^q}\frac{dt}{t}
 \lesssim_{q,\alpha}
 \int_1^\infty\frac{dt}{t\Llog(t)^\alpha}<\infty,
\]
since $\alpha>1$. Hence $A\in B_q$.
For $0<s\le1$, put
$t=A^{-1}(1/s)\ge1$. Convexity and $A(0)=0$, $A(1)=1$
give
\[
 1=A(1)\le\frac{A(t)}{t},
 \qquad\text{hence}\qquad
 t\le A(t)=\frac1s.
\]
Using the lower bound in \eqref{eq:young-growth},
we obtain
\[
 s[A^{-1}(1/s)]^q
 =st^q
 \lesssim_{q,\alpha}
 sA(t)[\log(e+t)]^\alpha
 =[\log(e+t)]^\alpha
 \le[\log(e+1/s)]^\alpha.
\]
This proves \eqref{eq:inverse}.

Finally, let $1<a<q$. The growth estimate for $A$
implies
\[
 t^a\lesssim_{q,\alpha,a}1+A(t),
 \qquad t\ge0.
\]
Hence, whenever
$\langle A(|f|/\lambda)\rangle_I\le1$,
\[
 \langle |f|^a\rangle_I
 \lesssim_{q,\alpha,a}
 \lambda^a
 \bigl(1+\langle A(|f|/\lambda)\rangle_I\bigr)
 \lesssim_{q,\alpha,a}\lambda^a.
\]
Taking the infimum over admissible $\lambda$
proves the claimed norm inequality.
\end{proof}

\begin{lem}\label{lem:optimization}
Let $\delta=3^{-k}$, $k\ge1$, $\kappa>0$ and $b\ge0$. Then
\begin{equation}\label{eq:optimization}
 \sup_{0<s\le1}\min\{1,(s/\delta)^\kappa\}
 [\log(e+1/s)]^b\lesssim_{\kappa,b}k^b.
\end{equation}
Also $\sup_{0<s\le1}s^\kappa[\log(e+1/s)]^b<\infty$.
\end{lem}
\begin{proof}
If $\delta\le s\le1$, then
\[
 \log(e+1/s)\le\log(e+1/\delta)\lesssim k.
\]
If $0<s<\delta$, put $z=\delta/s>1$. Since
\[
 \log(e+1/s)
 \le \log z+\log(e+1/\delta)
 \lesssim k(1+\log z),
\]
we obtain
\[
 (s/\delta)^\kappa[\log(e+1/s)]^b
 \lesssim k^b z^{-\kappa}(1+\log z)^b
 \lesssim_{\kappa,b}k^b.
\]
The second assertion follows in the same way from
\[
 \sup_{z\ge1}z^{-\kappa}(1+\log z)^b<\infty.
\]
\end{proof}

\subsection{The positive estimate and its sparse formulation}
A collection $\mathcal S$ of intervals is $\eta$-sparse if there are pairwise 
disjoint measurable sets $E_I\subset I$, $I\in\mathcal S$, with $|E_I|\ge\eta|I|$. 
Its positive sparse operator and form are
\[
 S_{\mathcal S}f=\sum_{I\in\mathcal S}\mean{|f|}{I}\ind_I,
 \qquad
 \Lambda_{\mathcal S}(f,g)=\sum_{I\in\mathcal S}\mean{|f|}{I}\mean{|g|}{I}|I|.
\]
In particular,
\begin{equation}\label{eq:sparse-pairing}
 \int S_{\mathcal S}(fu)\,gv
 =\Lambda_{\mathcal S}(fu,gv)\qquad(f,g\ge0).
\end{equation}
We recall the following special case of \cite[Theorem 5.1]{MR3591468}.

\begin{thm}[\cite{MR3591468}]\label{thm:Li}
Let $1<p<\infty$, let $A\in B_p$ and $B\in B_{p'}$ be
normalized Young functions, and let
$\psi,\phi:(0,\infty)\to(0,\infty)$ be nondecreasing functions
such that
\begin{equation}\label{eq:Li-integral}
 \int_{1/2}^\infty\left(\frac1{\psi(t)^{p'}}+
 \frac1{\phi(t)^p}\right)\frac{dt}{t}<\infty.
\end{equation}
Then, for every $\eta$-sparse family $\mathcal S$,
\begin{align*}
 &\|S_{\mathcal S}(\,\cdot\,u)\|_{L^p(u)\to L^p(v)}\\
 &\qquad \lesssim_{p,A,B,\psi,\phi,\eta}
 \sup_I
 \frac{\mean{u}{I}\mean{v}{I}^{1/p}}
      {\|u^{1/p}\|_{A,I}}
 \psi\bigl(\rho_{A,p}(u,I)\bigr)
 +
 \sup_I
 \frac{\mean{v}{I}\mean{u}{I}^{1/p'}}
      {\|v^{1/p'}\|_{B,I}}
 \phi\bigl(\rho_{B,p'}(v,I)\bigr).
\end{align*}
The implicit constant is independent of the weights
and the sparse family.
\end{thm}

To recover this formulation from \cite{MR3591468}, take
$p_0=1$, $q_0=\infty$, and substitute
\[
 w=u^{1-p},\qquad \sigma=v^{1-p'},
 \qquad F=fu,\qquad G=gv.
\]
Then
\[
 \|F\|_{L^p(w)}=\|f\|_{L^p(u)},
 \qquad
 \|G\|_{L^{p'}(\sigma)}=\|g\|_{L^{p'}(v)},
\]
and the two quotient characteristics become those above.

This substitution is valid for the weights in Theorem~\ref{thm:main},
since they are bounded above and bounded away from zero.
For general nonnegative densities, the estimate follows from
the testing argument in \cite[\S\S2--3 and 5]{Lerner22},
which avoids taking negative powers of $u$ and $v$.

We next explain how to reduce our notion of sparsity to that
of \cite{MR3591468}. By monotone convergence, it suffices to
consider a finite $\eta$-sparse family $\mathcal S$.
By the one-third trick, each $I\in\mathcal S$ is contained
in an interval $J(I)$ from one of finitely many dyadic grids,
with $|J(I)|\le C|I|$. The contribution of $I$ to the sparse form is at most $C$
times that of $J(I)$.
In each grid, the disjointness of the sets $E_I$ gives
\[
 \sum_{I:\,J(I)\subseteq R}|J(I)|
 \le C\sum_{I:\,J(I)\subseteq R}|I|
 \le \frac{C}{\eta}|R|
\]
for every dyadic interval $R$. In particular, each image
interval occurs at most $C/\eta$ times, so we may discard
repetitions at the cost of a bounded factor.

In each grid, arrange the remaining intervals by inclusion,
with the maximal intervals forming generation zero.
For an interval $J$, let $a_k(J)$ be the total length of
its descendants $k$ generations below it. Since $a_k(J)$
is nonincreasing in $k$, the preceding estimate gives
\[
 m a_m(J)\le \sum_{k=1}^m a_k(J)
 \le \frac{C}{\eta}|J|.
\]
Choose an integer $m>2C/\eta$ and group the intervals
according to their generation modulo $m$. For each $J$,
its strict subintervals in the same group lie in the union
of its $m$th generation descendants. Their union therefore
has length at most $|J|/2$, as required in \cite{MR3591468}.

The standard sparse domination of the Hilbert transform gives a fixed number 
of sparse families, with absolute sparsity, 
such that its bilinear pairing on compactly supported test functions is bounded 
by the corresponding sparse forms; see, 
for example, \cite[Theorem 1.4]{MR4402654} for a pointwise version. Combining 
this fact with \eqref{eq:sparse-pairing} 
and weighted duality transfers Theorem~\ref{thm:Li} to $\Hp$. 
Taking $\psi(t)=\mathcal L(t)^\beta$ and
$\phi(t)=\mathcal L(t)^\gamma$, the integrability
condition becomes
\[
 \int^\infty
 \left(
  \frac1{(\log t)^{\beta p'}}
  +\frac1{(\log t)^{\gamma p}}
 \right)\frac{dt}{t}<\infty,
\]
which holds exactly when $\beta>1/p'$ and $\gamma>1/p$.
Sparse domination of $H$ therefore gives the stated
positive estimate.

\section{Construction and estimates of the weights}
\label{sec:weights}

\subsection{The interval tree and the density}
Fix an integer $k\ge3$ and put
\begin{equation}\label{eq:parameters}
 \delta=3^{-k},\quad D=3^{k-1},\quad
 r=\frac1{\delta(D+1)}=\frac3{1+3\delta},\quad
 \vartheta=Dr\delta=\frac D{D+1}.
\end{equation}
Then $2<r<3$ and $0<\vartheta<1$. A triadic interval is an interval 
$[m3^{-n},(m+1)3^{-n})$, $m,n\in\Z$. For an interval $K$, write $K^m$ 
for its middle third and $c_K$ for its center. Start with $\Kcal_0=\{[0,1)\}$. 
Each $K\in\Kcal_j$ has length $\delta^j$; partition $K^m$ into its $D$ triadic 
subintervals of length $\delta|K|$ and include them in $\Kcal_{j+1}$. These are 
the canonical children of $K$.

For each $K\in\Kcal_j$, choose a triadic interval $P_K$ of length $\delta|K|$, 
adjacent to $K^m$ on either its left or its right. Its side will be specified in 
\eqref{eq:side-choice}. It is contained in $K$ and disjoint from the canonical children. 
We call $P_K$ the platform associated with $K$.
Platforms belonging to distinct canonical intervals of the same generation
are disjoint. If $L$ is a strict canonical descendant of $K$, then
$P_L\subset K^m$, whereas $P_K$ is disjoint from $K^m$.
Thus all platforms are pairwise disjoint. Set
\begin{equation}\label{eq:w-def}
 w=w_k=\sum_{j=0}^\infty r^{j+1}
 \sum_{K\in\Kcal_j}\ind_{P_K}.
\end{equation}
All geometric and mass estimates preceding \eqref{eq:side-choice} hold for 
arbitrary choices of sides.

\begin{lem}\label{lem:mass}
For $K\in\Kcal_j$,
\begin{equation}\label{eq:canonical-mass}
 w(K)=r^j|K|,\qquad w|_{P_K}=r^{j+1}.
\end{equation}
Moreover, $\int w=1$, and, for $E=\bigcup_K P_K^m$, $w(E)=1/3$. If
\begin{equation}\label{eq:trunc-def}
 u_{k,N}=\sum_{j=0}^{N-1}r^{j+1}\sum_{K\in\Kcal_j}\ind_{P_K},
 \qquad
 v_{k,N}(x)=
 \begin{cases}
 u_{k,N}(x)^{1-p},&u_{k,N}(x)>0,\\
 0,&u_{k,N}(x)=0.
 \end{cases}
\end{equation}
then
\begin{equation}\label{eq:tail}
 \|w-u_{k,N}\|_1=\vartheta^N,\qquad
 \int u_{k,N}=1-\vartheta^N\le1.
\end{equation}
\end{lem}
\begin{proof}
The platforms are pairwise disjoint, so
$w=r^{j+1}$ on $P_K$ for $K\in\mathcal K_j$.
Using $1-\vartheta=r\delta$, we obtain
\[
 w(K)
 =\sum_{n=0}^{\infty}
   D^n r^{j+n+1}\delta^{n+1}|K|
 =\frac{r^{j+1}\delta}{1-\vartheta}|K|
 =r^j|K|.
\]
In particular, $\int_{\mathbb R}w=1$, and
\[
 w(E)=\frac13\sum_K w(P_K)=\frac13.
\]
The total mass of the generation-$j$ platforms is
\[
 \sum_{K\in\mathcal K_j}w(P_K)
 =D^j r^{j+1}\delta^{j+1}
 =(1-\vartheta)\vartheta^j.
\]
Summing over $j<N$ and $j\ge N$, respectively, gives
\[
 \int_{\mathbb R}u_{k,N}=1-\vartheta^N,
 \qquad
 \|w-u_{k,N}\|_1=\vartheta^N.
\]
\end{proof}

\begin{lem}\label{lem:geometry}
For every integer $n\ge0$ and every triadic interval $R$
of length $\delta^n$,
\begin{equation}\label{eq:grid-mass}
 w(R)\le r^n|R|.
\end{equation}
For every canonical interval $K$,
\begin{equation}\label{eq:support-buffer}
 \{w>0\}\cap K\subset K^m\cup P_K,
 \qquad
 \dist(K^m\cup P_K,\partial K)\ge\frac{|K|}{4}.
\end{equation}
The same support inclusion and boundary separation hold for
$u_{k,N}$, uniformly in $N$.
\end{lem}

\begin{proof}
If $R\in\Kcal_n$, \eqref{eq:grid-mass} follows from
\eqref{eq:canonical-mass}.
Otherwise, any platform from generation $j\ge n$ is
contained in an interval of $\Kcal_n$ and hence is disjoint
from $R$. By triadic nesting, $R$ is therefore either
contained in a platform from some generation $j<n$,
where $w=r^{j+1}\le r^n$, or has zero $w$-mass.
This proves \eqref{eq:grid-mass}.

All descendant platforms of $K$ lie in $K^m$, which gives
the inclusion in \eqref{eq:support-buffer}.
Since $P_K$ is adjacent to $K^m$ and has length
$\delta|K|$,
\[
 \dist(K^m\cup P_K,\partial K)
 \ge(1/3-\delta)|K|\ge |K|/4.
\]
Finally, $0\le u_{k,N}\le w$, so the same geometric
properties hold for the truncated densities.
\end{proof}

\subsection{The choice of sides and the Hilbert-transform lower bound}
Assume that the platforms at generations below $j$
have been chosen, and let
\[
 w_{<j}
 =\sum_{i=0}^{j-1}r^{i+1}
   \sum_{L\in\mathcal K_i}\mathbf1_{P_L}.
\]
For $K\in\mathcal K_j$, define
\begin{equation}\label{eq:F-def}
 F_K=\int_\R\frac{w_{<j}(y)}{c_K-y}\,dy
 +\sum_{\substack{L\in\Kcal_j\\L\ne K}}
 \frac{r^j|L|}{c_K-c_L}.
\end{equation}
The integral is nonsingular since earlier platforms are outside $K$. Set
\begin{equation}\label{eq:side-choice}
 P_K\text{ to the right of }K^m\text{ if }F_K\ge0,
 \qquad P_K\text{ to the left if }F_K<0.
\end{equation}
Since the intervals in $\mathcal K_j$ and their
masses are independent of the platform locations,
this rule determines the choices recursively.

\begin{lem}\label{lem:H-lower}
For $k>3000$ and every $x\in E=\bigcup_KP_K^m$,
\begin{equation}\label{eq:H-lower}
 |Hw(x)|\ge\frac{k}{3}w(x).
\end{equation}
\end{lem}
\begin{proof}
Fix $K\in\Kcal_j$ and $x\in P_K^m$. Write $l=|K|$, $h=\delta l$ and 
$a=r^{j+1}=w(x)$. The support inside $K$ consists of $P_K$ and the 
descendants in $J=K^m$. Let
\[
 S=\operatorname{p.v.}\int_{P_K}\frac{a}{x-y}\,dy,
 \qquad T=\int_J\frac{w(y)}{x-y}\,dy.
\]
We have the exact decomposition
\begin{equation}\label{eq:H-decompose}
 Hw(x)=S+T+F_K+R_1+R_2,
\end{equation}
where
\begin{align*}
 R_1=\int_{K^c}\left(\frac1{x-y}-\frac1{c_K-y}\right)w(y)\,dy,
 R_2=\sum_{\substack{L\in\Kcal_j\\L\ne K}}
 \int_L\left(\frac1{c_K-y}-\frac1{c_K-c_L}\right)w(y)\,dy.
\end{align*}
The decomposition follows from
$w=w_{<j}$ outside the level-$j$ canonical intervals
and $w(L)=r^j|L|$ for $L\in\mathcal K_j$.
All terms except the integral over $P_K$ are
nonsingular at $x$.

If $P_K=[b,b+h)$, then
\[
 |S|=\Big|a\log\frac{x-b}{b+h-x}\Big|\le a\log2,
\]
since both distances are between $h/3$ and $2h/3$. Also $|x-c_K|\le l/6+h\le l/4$. 
For $y\notin K$, $|y-c_K|\ge l/2$ and $|x-y|\ge|y-c_K|/2$, hence
\[
 \left|\frac1{x-y}-\frac1{c_K-y}\right|
 \le\frac{l}{2|y-c_K|^2}.
\]
Index the triadic grid intervals of length $l$ other than $K$ by 
$n\in\Z\setminus\{0\}$, with centers $c_K+nl$. Their masses are at 
most $r^j l$ by \eqref{eq:grid-mass}. Consequently
\[
 |R_1|\le\frac{r^j}{2}\sum_{n\ne0}\frac1{(|n|-1/2)^2}
 \le6r^j.
\]
For $L\in\Kcal_j$, $L\ne K$, write $c_L=c_K+nl$, $n\ne0$. For $y\in L$,
\[
 \left|\frac1{c_K-y}-\frac1{c_K-c_L}\right|
 \le\frac{1}{2|n|(|n|-1/2)l}.
\]
Since $w(L)=r^j l$, summing over the subset of grid intervals in $\Kcal_j$ gives
\[
 |R_2|\le r^j\sum_{n=1}^\infty\frac1{n(n-1/2)}\le4r^j.
\]
Here the two numerical estimates follow from
\[
 \sum_{n\ge1}(n-1/2)^{-2}\le4+\int_1^\infty(x-1/2)^{-2}\,dx=6,
 \qquad \sum_{n\ge1}n^{-2}\le2.
\]
It follows that
\begin{equation}\label{eq:H-errors}
 |S|+|R_1|+|R_2|\le20a.
\end{equation}

The choice of $P_K$ makes $T$ and $F_K$ have the
same sign. Hence
\[
 |T+F_K|\ge |T|.
\]
It therefore suffices to obtain a lower bound for $|T|$.
Order the $D$ canonical children of $K$ by their distance from $P_K$, 
calling them $L_1,\ldots,L_D$. Each has length $h$ and mass $ah$. 
For $y\in L_i$, $|x-y|\le(i+1)h$, so
\begin{equation}\label{eq:harmonic-sum}
 |T|\ge\sum_{i=1}^D\frac{w(L_i)}{(i+1)h}
 =a\sum_{i=1}^D\frac1{i+1}
 \ge a\bigl((k-1)\log3-\log2\bigr)\ge\frac{k}{2}a.
\end{equation}
The last inequality holds for $k\ge4$.
Combining \eqref{eq:H-decompose}--\eqref{eq:harmonic-sum} gives
\[
 |Hw(x)|\ge(k/2-20)a\ge(k/3)a.
\]
for $k >3000$, as required.
\end{proof}

\subsection{Finite blocks and arbitrary intervals}
Fix $p\in(1,\infty)$ and take $k>3000$ large enough that
\begin{equation}\label{eq:geometric-ratio}
 \delta r^{p+1}<1/2.
\end{equation}
In this subsection $u=u_{k,N}$, $v=v_{k,N}$ are the finite densities in 
\eqref{eq:trunc-def}. All constants are independent of $N$. 
Ratios of the form $u(F)^2/v(F)$ are understood
to be zero when $v(F)=0$; then $u(F)=0$ as well.
\begin{lem}\label{lem:blocks}
For $K\in\Kcal_j$, $j<N$, and $b=r^j$,
\begin{equation}\label{eq:full-block}
 u(K)\le b|K|,\qquad
 v(K)\ge(rb)^{1-p}\delta|K|,\qquad
 u(K)^2\le r^{p-1}\delta^{-1}b^{p+1}|K|v(K).
\end{equation}
If $F$ is a measurable part of a retained platform of height $h$, then
\begin{equation}\label{eq:platform-energy}
 u(F)^2=h^{p+1}|F|v(F).
\end{equation}
\end{lem}
\begin{proof}
The first inequality follows from $u\le w$ and \eqref{eq:canonical-mass}. 
The platform $P_K$ is retained and has length
$\delta|K|$ and density $rb$, 
so its contribution to $v(K)$ gives the second inequality. Dividing the square 
of the first bound by the second proves the third. On $F$, $u=h$ and $v=h^{1-p}$; 
hence $u(F)^2/v(F)=h^{p+1}|F|$.
\end{proof}

\begin{lem}[Endpoint intervals]\label{lem:endpoint}
Let $K\in\Kcal_j$, $j<N$, and $b=r^j$. If $P\subset K$ is an interval sharing 
either endpoint with $K$, then
\begin{equation}\label{eq:endpoint}
 u(P)^2\le C_p\delta^{-1}b^{p+1}|P|v(P).
\end{equation}
\end{lem}
\begin{proof}
Assume $u(P)>0$. Starting with $K_0=K$, retain
$E_n=P\cap P_{K_n}$ and all canonical children of
$K_n$ contained in $P$. Discard zero-mass pieces.
At each step, $P\cap K_n$ is an interval sharing
an endpoint with $K_n$. Hence at most one canonical
child of $K_n$ meets $P$ without being contained in $P$.
If such a child has positive mass, call it
$K_{n+1}$ and continue inside it. The procedure
stops after at most $N-j$ steps.

Let $\mathcal C_n$ be the complete children retained
at step $n$. Then
\[
 |K_n|=\delta^n|K|,
 \qquad
 \sum_{L\in\mathcal C_n}|L|\le |K_n|/3,
 \qquad
 |E_n|\le\delta|K_n|.
\]

On $E_n$ the density is $br^{n+1}$, and every
$L\in\mathcal C_n$ belongs to $\Kcal_{j+n+1}$.
Using \eqref{eq:platform-energy}, \eqref{eq:full-block} and $r<3$, we obtain
\[
 \frac{u(E_n)^2}{v(E_n)}
 +\sum_{L\in\mathcal C_n}\frac{u(L)^2}{v(L)}
 \lesssim_p
 \delta^{-1}b^{p+1}|K|(\delta r^{p+1})^n.
\]
These pieces form a finite disjoint collection
$\mathcal F$ carrying all the mass of $P$.
By Cauchy--Schwarz and $\delta r^{p+1}<1/2$,
\[
 \begin{aligned}
 u(P)^2
 &\le v(P)\sum_{F\in\mathcal F}
             \frac{u(F)^2}{v(F)}\\
 &\lesssim_p
 \delta^{-1}b^{p+1}|K|v(P)
 \sum_{n\ge0}(\delta r^{p+1})^n\\
 &\lesssim_p
 \delta^{-1}b^{p+1}|K|v(P).
 \end{aligned}
\]
By \eqref{eq:support-buffer}, the positive support of $u$
in $K$ is at distance at least $|K|/4$ from either endpoint.
Since $P$ shares an endpoint with $K$ and $u(P)>0$,
$|K|\le4|P|$. This proves \eqref{eq:endpoint}.
\end{proof}

\begin{prop}[All-interval moment estimate]\label{prop:all-interval}
For every bounded interval $I$ with $u(I)>0$, there is $a=a(I)>0$ such that
\begin{equation}\label{eq:all-interval}
 u\ge a\text{ on }I\cap\{u>0\},\qquad
 \mean{u}{I}\le C a,\qquad
 u(I)^2\le C_p\delta^{-1}a^{p+1}|I|v(I).
\end{equation}
\end{prop}
\begin{proof}
First assume that $I\subset[0,1)$.
Choose the canonical interval $K\in\Kcal_j$ of largest generation
that contains $I$. Such an interval exists because the root
contains $I$ and $\delta^j<|I|$ for all sufficiently large $j$.
It is unique, since canonical intervals are nested or disjoint.
Moreover, $j<N$, since canonical intervals at generation $N$
have zero retained mass. Set $a=r^{j+1}$.
All retained platforms inside $K$ have density at least $a$,
so $u\ge a$ on $I\cap\{u>0\}$.

Partition the positive support in $I$ into the part
$F_0=I\cap P_K$, the complete canonical children of $K$
contained in $I$, and the portions of the at most two partially
intersected children. Discard every zero-mass piece.
Since $I$ is not contained in any child, each partial portion
shares an endpoint with that child.
All children have reference density $a$.
For a complete child $L$ of positive retained mass,
Lemma~\ref{lem:blocks} gives
\[
 \frac{u(L)^2}{v(L)}
 \le C_p\delta^{-1}a^{p+1}|L|.
\]
For an endpoint portion $P\subset L$, Lemma~\ref{lem:endpoint}
gives the same bound with $|P|$ in place of $|L|$.
For the platform part, \eqref{eq:platform-energy} gives
\[
 \frac{u(F_0)^2}{v(F_0)}=a^{p+1}|F_0|
 \le\delta^{-1}a^{p+1}|F_0|.
\]
Summing over the resulting finite collection $\mathcal F$,
whose pieces have total length at most $|I|$, gives
\[
 \sum_{F\in\mathcal F}\frac{u(F)^2}{v(F)}
 \le C_p\delta^{-1}a^{p+1}|I|.
\]
As in the proof of Lemma~\ref{lem:endpoint}, Cauchy--Schwarz yields
\[
 u(I)^2\le v(I)
 \sum_{F\in\mathcal F}\frac{u(F)^2}{v(F)}
 \le C_p\delta^{-1}a^{p+1}|I|v(I).
\]

To estimate the average, a complete child satisfies
$u(L)\le a|L|$, and the density on $F_0$ equals $a$.
If an endpoint portion $P\subset L$ has positive mass,
\eqref{eq:support-buffer} gives $|P|\ge|L|/4$. Hence
\[
 u(P)\le u(L)\le a|L|\le4a|P|.
\]
Summing over the partition gives $u(I)\le4a|I|$.

For a general interval $I$ with $u(I)>0$, apply
the preceding argument to $I_0=I\cap[0,1)$.
The masses of both densities are unchanged,
whereas $|I_0|\le|I|$. Thus the same $a$ satisfies
all three conclusions for $I$.
\end{proof}

\section{Proof of the one-dimensional counterexamples}
\label{sec:proof}

\subsection{The two quotient estimates}
Fix $1<p<\infty$, $\alpha>1$, and $\beta,\gamma\ge0$.
Let $k>3000$ satisfy \eqref{eq:geometric-ratio}, and let $N\ge1$.
Set $A=A_{p,\alpha}$ and $B=A_{p',\alpha}$ as in
Lemma~\ref{lem:young}, and let $u=u_{k,N}$, $v=v_{k,N}$.
For an interval $I$ with $u(I)>0$, choose $a$ from
Proposition~\ref{prop:all-interval} and write
\begin{equation}\label{eq:scaled}
 m=\mean{u}{I},\quad n=\mean{v}{I},\quad
 t=m/a,\quad s=a^{p-1}n.
\end{equation}
Since $v=u^{1-p}$ on the positive set and $u\ge a$ there,
\begin{equation}\label{eq:st}
 0<s\le1,\qquad t\le C,\qquad t^2\le C_p s/\delta.
\end{equation}
For the last inequality, substitute $u(I)=at|I|$ and $v(I)=a^{1-p}s|I|$ in 
\eqref{eq:all-interval}, and cancel $a^2|I|^2$.

\begin{prop}\label{prop:forward}
Uniformly in $N$,
\begin{equation}\label{eq:forward}
 \Du_{p,A,\beta}(u_{k,N},v_{k,N})\lesssim_{p,\alpha,\beta}
 k^{\alpha/p+\beta}.
\end{equation}
\end{prop}
\begin{proof}
Fix an interval $I$ with positive mass and use the
notation above. Since $u\ge a$ on its positive set
and $v=u^{1-p}$ there,
\[
 s=\frac1{|I|}
   \int_{I\cap\{u>0\}}\left(\frac{a}{u}\right)^{p-1}
 \le \frac{|I\cap\{u>0\}|}{|I|}.
\]
Thus, for every $\lambda>0$,
\[
 \bigl\langle A(u^{1/p}/\lambda)\bigr\rangle_I
 \ge sA(a^{1/p}/\lambda),
\]
which implies
\[
 \|u^{1/p}\|_{A,I}^p
 \ge \frac{a}{[A^{-1}(1/s)]^p}.
\]
By \eqref{eq:inverse},
\[
 \frac{m^pn}{\|u^{1/p}\|_{A,I}^p}
 \le t^ps[A^{-1}(1/s)]^p
 \lesssim_{p,\alpha}t^p\mathcal L(1/s)^\alpha,
\]
and, since $t\lesssim1$,
\[
 \rho_{A,p}(u,I)^p
 \le t[A^{-1}(1/s)]^p
 \lesssim_{p,\alpha}
 s^{-1}\mathcal L(1/s)^\alpha.
\]
Consequently,
\[
 \mathcal L(\rho_{A,p}(u,I))
 \lesssim_{p,\alpha}\mathcal L(1/s).
\]
By \eqref{eq:st},
$t^p\lesssim_p\min\{1,(s/\delta)^{p/2}\}$.
Combining the preceding estimates with
Lemma~\ref{lem:optimization}, we obtain
\[
 \left[
  \frac{mn^{1/p}}{\|u^{1/p}\|_{A,I}}
  \mathcal L(\rho_{A,p}(u,I))^\beta
 \right]^p
 \lesssim
 \min\{1,(s/\delta)^{p/2}\}
 \mathcal L(1/s)^{\alpha+p\beta}
 \lesssim k^{\alpha+p\beta}.
\]
Taking $p$th roots and the supremum over $I$
proves \eqref{eq:forward}.
\end{proof}

\begin{prop}\label{prop:reverse}
For every fixed $\gamma\ge0$, uniformly in $k,N$,
\begin{equation}\label{eq:reverse}
 \Dv_{p,B,\gamma}(u_{k,N},v_{k,N})\lesssim_{p,\alpha,\gamma}1.
\end{equation}
\end{prop}
\begin{proof}
Choose $q=(1+p')/2\in(1,p')$ and put $q'=q/(q-1)$.
Fix an interval $I$ with positive mass, and use the notation
in \eqref{eq:scaled}. By Proposition~\ref{prop:all-interval},
$u\ge a$ on its positive set. Since $v=u^{1-p}$ there,
we have $0\le v\le a^{1-p}$.

As $q/p'-1<0$, on $\{v>0\}$ we obtain
\[
 v^{q/p'}
 =v\,v^{q/p'-1}
 \ge v\,(a^{1-p})^{q/p'-1}.
\]
The inequality also holds where $v=0$, since both sides
then vanish. Applying \eqref{eq:embedding} to $v^{1/p'}$
gives
\begin{equation}\label{eq:reverse-norm}
\begin{aligned}
 \|v^{1/p'}\|_{B,I}
 \gtrsim_{p,\alpha,q}
 \mean{v^{q/p'}}{I}^{1/q}
 \ge
 a^{(1-p)(1/p'-1/q)}n^{1/q}
 =a^{(1-p)/p'}s^{1/q}.
\end{aligned} 
\end{equation}
Here we used $n=a^{1-p}s$ from \eqref{eq:scaled}.
Consequently,
\[
 \rho_{B,p'}(v,I)
 =\frac{n^{1/p'}}{\|v^{1/p'}\|_{B,I}}
 \lesssim_{p,\alpha,q}
 \frac{(a^{1-p}s)^{1/p'}}
      {a^{(1-p)/p'}s^{1/q}}
 =s^{1/p'-1/q}.
\]
Since $q<p'$ and $0<s\le1$, taking logarithms yields
\begin{equation} \label{eq:log-rho-v}
\begin{aligned}
 \Llog(\rho_{B,p'}(v,I))
 \le
 \log(e+C)
 +\left(\frac1q-\frac1{p'}\right)\log\frac1s
 \lesssim_{p,\alpha,q}\Llog(1/s),
\end{aligned} 
\end{equation}
where $C$ depends only on $p,\alpha,q$.
We get
\begin{align*}
 \frac{nm^{1/p'}}{\|v^{1/p'}\|_{B,I}}
 \lesssim_{p,\alpha,q}
 \frac{(a^{1-p}s)(at)^{1/p'}}
      {a^{(1-p)/p'}s^{1/q}}
 =t^{1/p'}s^{1/q'}.
\end{align*}

Combining this estimate with \eqref{eq:log-rho-v}
and $t\le C$ from \eqref{eq:st}, we conclude that
\[
 \frac{nm^{1/p'}}{\|v^{1/p'}\|_{B,I}}
 \Llog(\rho_{B,p'}(v,I))^\gamma
 \lesssim_{p,\alpha,\gamma}
 s^{1/q'}\Llog(1/s)^\gamma
 \lesssim_{p,\alpha,\gamma}1.
\]
The last bound follows from the second assertion of
Lemma~\ref{lem:optimization}, since $1/q'>0$.
Taking the supremum over $I$ proves \eqref{eq:reverse}.
Intervals with zero mass contribute zero.
\end{proof}

\subsection{Finite truncation and positive perturbation}

We first choose a finite truncation that retains the
Hilbert-transform lower bound. We then add a small positive
constant to both densities and show that the quotient estimates
are preserved.
\begin{lem}\label{lem:finite-lower}
For each sufficiently large $k$ there is a finite $N=N(k)$ such that
\begin{equation}\label{eq:finite-lower}
 \|Hu_{k,N}\|_{L^p(v_{k,N})}\ge c_p k,
 \qquad \|\ind_{[0,1)}\|_{L^p(u_{k,N})}\le1.
\end{equation}
\end{lem}
\begin{proof}
Choose $J$ so that $\vartheta^J\le1/2$, and let
$E_0$ be the union of $P_K^m$ over generations
$j<J$. Then
\[
 w(E_0)=\frac13(1-\vartheta^J)\ge\frac16.
\]
For $N\ge J$, all these platforms are retained. Their lengths are at 
least $\delta^J$, and their middle thirds have distance at least $\delta^J/3$ 
from the complement of their respective platforms. The density $w-u_{k,N}$ 
vanishes on every retained platform. Therefore
\[
 \sup_{x\in E_0}|H(w-u_{k,N})(x)|
 \le3\delta^{-J}\|w-u_{k,N}\|_1
 =3\delta^{-J}\vartheta^N.
\]
Take $N\ge J$ large enough that this is at most $k/6$. This choice is finite 
since $\vartheta<1$. On $E_0$, Lemma~\ref{lem:H-lower} and $w\ge1$ give
\[
 |Hu_{k,N}|\ge(k/3)w-k/6\ge(k/6)w.
\]
Here $u_{k,N}=w$ and $v_{k,N}=w^{1-p}$. Consequently
\[
 \int|Hu_{k,N}|^pv_{k,N}
 \ge(k/6)^p\int_{E_0}w^p w^{1-p}
 \ge\frac16(k/6)^p.
\]
The input bound follows from $\int u_{k,N}\le1$.
The quotient estimates in Propositions~\ref{prop:forward}
and \ref{prop:reverse} hold uniformly in $N$, so they remain
valid for this choice of $N=N(k)$.
\end{proof}

We next show that adding a small positive constant preserves
the quotient bounds.

\begin{lem}\label{lem:positive}
Let $u,v$ be bounded, nonnegative, compactly supported densities
with the same positive set, and let $A,B$ be normalized Young
functions. Put $U=u+\eps$ and $V=v+\eps$, where $0<\eps\le1$.
For fixed $p>1$ and $\beta,\gamma\ge0$,
\begin{align}
 \Du_{p,A,\beta}(U,V)^p
 &\le C_{p,\beta}\Du_{p,A,\beta}(u,v)^p+o(1),
 \label{eq:positive-u}\\
 \Dv_{p,B,\gamma}(U,V)^{p'}
 &\le C_{p,\gamma}\Dv_{p,B,\gamma}(u,v)^{p'}+o(1),
 \label{eq:positive-v}
\end{align}
as $\eps\downarrow0$. The errors may depend on the fixed
$L^\infty$ bounds of $u,v$.
\end{lem}

\begin{proof}
Set $M_u=\max\{1,\|u\|_\infty\}$ and $M_v=\|v\|_\infty$.
For a fixed interval $I$, write
\[
 m=\mean{u}{I},\quad n=\mean{v}{I},\quad
 h_\eps=\|(u+\eps)^{1/p}\|_{A,I}^p,\quad
 h_0=\|u^{1/p}\|_{A,I}^p.
\]
Monotonicity and \eqref{eq:norm-basic}, together with
$u^{1/p}\ge u/M_u^{1/p'}$, give
\begin{equation}\label{eq:h-positive}
 h_\eps\ge h_0,\qquad h_\eps\ge\eps,\qquad
 h_\eps\ge\frac{m^p}{M_u^{p-1}}.
\end{equation}
Expanding the numerator and using \eqref{eq:h-positive}, we obtain
\begin{equation}\label{eq:positive-unbumped}
 \frac{(m+\eps)^p(n+\eps)}{h_\eps}
 \lesssim_p
 \frac{m^pn}{h_0}
 +\eps M_u^{p-1}+\eps^{p-1}M_v+\eps^p,
\end{equation}
where the first term is zero when $m=0$.
For $m>0$, \eqref{eq:h-positive} also yields
\[
 \rho_{A,p}(U,I)^p
 =\frac{m+\eps}{h_\eps}
 \le\frac{m}{h_0}+1
 =\rho_{A,p}(u,I)^p+1,
\]
so
\[
 \Llog\bigl(\rho_{A,p}(U,I)\bigr)
 \lesssim_p\Llog\bigl(\rho_{A,p}(u,I)\bigr).
\]
After multiplication by the logarithmic factor, the first
term in \eqref{eq:positive-unbumped} is bounded by
$C_{p,\beta}\Du_{p,A,\beta}(u,v)^p$.
For the remaining terms, use the uniform bound
\[
 \rho_{A,p}(U,I)^p\le\frac{M_u+1}{\eps}.
\]
Their total contribution is at most
\begin{equation}\label{eq:positive-error}
 C_{p,\beta}
 \bigl(\eps M_u^{p-1}+\eps^{p-1}M_v+\eps^p\bigr)
 \left[1+\log\frac{M_u+1}{\eps}\right]^{p\beta},
\end{equation}
which tends to zero independently of $I$ as $\eps\downarrow0$.
Taking the supremum over $I$ proves \eqref{eq:positive-u}.
Interchanging $(p,A,\beta,u,v)$ and $(p',B,\gamma,v,u)$
gives \eqref{eq:positive-v}.
\end{proof}

\subsection{Completion of the proof}

\begin{proof}[Proof of Theorem~\ref{thm:main}]
Assume $\beta<1/p'$ and choose $1<\alpha<p(1-\beta)$.
Set $A=A_{p,\alpha}$ and $B=A_{p',\alpha}$.
For each sufficiently large $k$, choose $N(k)$ by
Lemma~\ref{lem:finite-lower} and write
$u=u_{k,N(k)}$, $v=v_{k,N(k)}$.
With $k$ fixed, Lemma~\ref{lem:positive} allows us to choose
$\eps_k\in(0,1]$ so that both errors in
\eqref{eq:positive-u}--\eqref{eq:positive-v} are at most one.
Put
\[
 U_k=u+\eps_k,\qquad V_k=v+\eps_k.
\]
Then $U_k,V_k,U_k^{-1},V_k^{-1}\in L^\infty(\R)$, and
Propositions~\ref{prop:forward} and~\ref{prop:reverse}, together
with \eqref{eq:positive-u}--\eqref{eq:positive-v}, give
\[
 \Du_{p,A,\beta}(U_k,V_k)\lesssim k^{\alpha/p+\beta},
 \qquad
 \Dv_{p,B,\gamma}(U_k,V_k)\lesssim1.
\]
Taking $f_k=u/(u+\eps_k)$, we have $f_kU_k=u$ and
\[
 \|f_k\|_{L^p(U_k)}^p
 =\int_\R\frac{u^p}{(u+\eps_k)^{p-1}}
 \le\int_\R u\le1.
\]
By \eqref{eq:finite-lower} and $V_k\ge v$,
\[
 \|H(f_kU_k)\|_{L^p(V_k)}
 \ge\|Hu\|_{L^p(v)}\gtrsim_p k.
\]
This proves \eqref{eq:main-bounds}. Since $\alpha/p+\beta<1$,
\begin{equation}\label{eq:diverging-ratio}
 \frac{\Hp(U_k,V_k)}
 {\Du_{p,A,\beta}(U_k,V_k)+\Dv_{p,B,\gamma}(U_k,V_k)}
 \gtrsim k^{1-\alpha/p-\beta}\longrightarrow\infty.
\end{equation}

For part~(ii), fix $1<\alpha<p'(1-\gamma)$ and set
$A=A_{p,\alpha}$ and $B=A_{p',\alpha}$.
Apply part~(i) at exponent $p'$, with Young functions
$B,A$ and logarithmic exponents $(\gamma,\beta)$.
Denote the resulting weights by $(U_k^*,V_k^*)$
and set $U_k=V_k^*$ and $V_k=U_k^*$.
By \eqref{eq:duality}, the operator lower bound
is preserved. Moreover,
\eqref{eq:du-def}--\eqref{eq:dv-def} give
\[
 \begin{aligned}
 \Du_{p,A,\beta}(U_k,V_k)
 &=\Dv_{p',A,\beta}(U_k^*,V_k^*)
 \lesssim 1,\\
 \Dv_{p,B,\gamma}(U_k,V_k)
 &=\Du_{p',B,\gamma}(U_k^*,V_k^*)
 \lesssim k^{\alpha/p'+\gamma}.
 \end{aligned}
\]
This proves \eqref{eq:dual-bounds}.
\end{proof}

\begin{rem}\label{rem:scope}
When $\beta=\gamma=\theta$, Theorems~\ref{thm:main}
and~\ref{thm:Li} show that the estimate fails for
$\theta<\max\{1/p,1/p'\}$ and holds for
$\theta>\max\{1/p,1/p'\}$.
In particular, the threshold is $1/2$ when $p=2$.
The restriction $\alpha>1$, needed for $A\in B_p$ and
$B\in B_{p'}$, prevents the construction from reaching
either logarithmic endpoint.
\end{rem}

\begin{cor}\label{cor:sparse-failure}
Let $1<p<\infty$ and $\beta,\gamma\ge0$.
If $\beta<1/p'$ or $\gamma<1/p$, there exist fixed normalized
Young functions $A\in B_p$ and $B\in B_{p'}$ for which
\[
 \Lambda_{\mathcal S}(fu,gv)
 \le C\bigl(\Du_{p,A,\beta}(u,v)+\Dv_{p,B,\gamma}(u,v)\bigr)
 \|f\|_{L^p(u)}\|g\|_{L^{p'}(v)}
\]
cannot hold uniformly over weights $u,v$, dyadic grids,
$1/2$-sparse families $\mathcal S$, and bounded compactly
supported $f,g$. This remains the case when both weights
are bounded, strictly positive, and have bounded reciprocals.
\end{cor}

\begin{proof}
Choose $A,B$ and $(U_k,V_k)$ from the corresponding part
of Theorem~\ref{thm:main}. If the asserted estimate held,
sparse domination of $H$, followed by weighted duality
and density, would give
\[
 \Hp(U_k,V_k)
 \lesssim
 \Du_{p,A,\beta}(U_k,V_k)+\Dv_{p,B,\gamma}(U_k,V_k),
\]
with a constant independent of $k$.
This contradicts \eqref{eq:diverging-ratio} in part~(i),
and \eqref{eq:dual-bounds} in part~(ii), since
$\alpha/p'+\gamma<1$.

In fact, the sparse family can be chosen independently of the
weights. Indeed, by the reduction in Section~\ref{sec:prelim}
and monotone convergence, for each integer $n\ge1$ there is
a finite dyadic family satisfying the sparsity condition of
\cite{MR3591468} for which the asserted inequality fails with
$C=n$. By H\"older's inequality over the disjoint maximal
intervals, the failure must already occur on one of the
corresponding subtrees. By translation and dilation, we may
assume that its maximal interval is $[n,n+1)$, since the
quotient characteristics are invariant under this change of
variables and both sides of the inequality scale by the same
factor. The union of these subtrees is a single dyadic sparse
family satisfying the same sparsity condition, and the
inequality fails for every $C>0$ by taking test functions
supported on the corresponding maximal intervals.
\end{proof}

\section{Extension to Riesz transforms in higher dimensions}
\label{sec:riesz}

The following lemma transfers the one-dimensional estimates to $\R^d$.

\begin{lem}\label{lem:riesz-transfer}
Fix $1<p<\infty$, normalized Young functions $A\in B_p$,
$B\in B_{p'}$, and $\beta,\gamma\ge0$.
Let $U,V$ be bounded strictly positive densities on $\R$
with bounded reciprocals. For $d\ge2$ and $1\le j\le d$, put
\[
 \widetilde U(x)=U(x_j),\qquad
 \widetilde V(x)=V(x_j).
\]
Then
\begin{align}
 \Du_{p,A,\beta}(\widetilde U,\widetilde V)
 &=\Du_{p,A,\beta}(U,V),\label{eq:cylinder-du}\\
 \Dv_{p,B,\gamma}(\widetilde U,\widetilde V)
 &=\Dv_{p,B,\gamma}(U,V),\label{eq:cylinder-dv}
\end{align}
and
\begin{equation}\label{eq:riesz-transfer}
 \mathcal N_{p,j}^{(d)}(\widetilde U,\widetilde V)
 \ge\frac1\pi\Hp(U,V).
\end{equation}
\end{lem}

\begin{proof}
By permuting coordinates, assume $j=1$.
For every cube $Q=I\times Q'$, Fubini's theorem gives
\[
 \mean{\widetilde U}{Q}=\mean{U}{I},\qquad
 \|\widetilde U^{1/p}\|_{A,Q}=\|U^{1/p}\|_{A,I},
\]
and similarly for $V$, $B$, and $p'$.
Thus each cube quotient equals the corresponding interval
quotient. Every bounded interval is the first projection of
a cube, so taking suprema proves
\eqref{eq:cylinder-du}--\eqref{eq:cylinder-dv}.

Direct integration of the kernel in \eqref{eq:Riesz-def} gives
\begin{equation}\label{eq:integrated-kernel}
 c_d\int_{\R^{d-1}}
 \frac{t}{(t^2+|\eta|^2)^{(d+1)/2}}\,d\eta
 =\frac{c_d\pi^{(d-1)/2}}{\Gamma((d+1)/2)}\frac1t
 =\frac1{\pi t},\qquad t\ne0.
\end{equation}
Fix $0\ne g\in C_c^\infty(\R)$ and $0<\theta<1$, and put
\[
 B_L=[-L,L]^{d-1},\qquad
 G_L(s,z)=g(s)\ind_{B_L}(z).
\]
The full transverse principal-value integral equals
$\pi^{-1}Hg(s)$ by \eqref{eq:integrated-kernel} and
\eqref{eq:H-def}. Indeed, subtracting
$g(s)\ind_{\{|s-t|<1\}}$ makes the integral absolutely
convergent; the subtracted term vanishes under spherical
truncation by oddness in $s-t$.
For $z\in B_{\theta L}$ and $y'\notin B_L$,
$|z-y'|\ge(1-\theta)L$. Hence
\begin{align*}
 &\left|R_1G_L(s,z)-\frac1\pi Hg(s)\right|\\
 &\quad=
 c_d\left|
 \int_\R\int_{\R^{d-1}\setminus B_L}
 \frac{(s-t)g(t)}
 {((s-t)^2+|z-y'|^2)^{(d+1)/2}}\,dy'\,dt
 \right|\\
 &\quad\le
 c_d\|g\|_1
 \int_{|\eta|\ge(1-\theta)L}|\eta|^{-d}\,d\eta\\
 &\quad\lesssim_d
 \|g\|_1\int_{(1-\theta)L}^\infty r^{-2}\,dr
 =\frac{\|g\|_1}{(1-\theta)L}.
\end{align*}
In particular, $R_1G_L(s,Ly)\to\pi^{-1}Hg(s)$
for $s\in\R$ and $y\in[-\theta,\theta]^{d-1}$.

Since
\[
 \|G_L/\widetilde U\|_{L^p(\widetilde U)}^p
 =(2L)^{d-1}\|g\|_{L^p(U^{1-p})}^p,
\]
restricting the output to $\R\times B_{\theta L}$ and
changing variables $z=Ly$ give
\begin{align*}
 &\mathcal N_{p,1}^{(d)}(\widetilde U,\widetilde V)
   \|g\|_{L^p(U^{1-p})}\\
 &\quad\ge
 \left(
 \frac1{2^{d-1}}
 \int_\R\int_{[-\theta,\theta]^{d-1}}
 |R_1G_L(s,Ly)|^pV(s)\,dy\,ds
 \right)^{1/p}.
\end{align*}
Letting $L\to\infty$ and applying Fatou's lemma, we obtain
\[
 \mathcal N_{p,1}^{(d)}(\widetilde U,\widetilde V)
 \|g\|_{L^p(U^{1-p})}
 \ge\frac{\theta^{(d-1)/p}}{\pi}\|Hg\|_{L^p(V)}.
\]
Now let $\theta\uparrow1$ and take the supremum over $g$:
\[
 \mathcal N_{p,1}^{(d)}(\widetilde U,\widetilde V)
 \ge\frac1\pi
 \sup_{0\ne g\in C_c^\infty(\R)}
 \frac{\|Hg\|_{L^p(V)}}{\|g\|_{L^p(U^{1-p})}}
 =\frac1\pi\Hp(U,V).
\]
The last equality follows because multiplication by $U$
is an isometric isomorphism from $L^p(U)$ onto
$L^p(U^{1-p})$. Moreover, $U^{1-p}$ and $V$ are comparable
to $1$, so the norm of $H:L^p(U^{1-p})\to L^p(V)$
can be computed on $C_c^\infty(\R)$.
This proves \eqref{eq:riesz-transfer}.
\end{proof}

\begin{proof}[Proof of Theorem~\ref{thm:riesz}]
Take the weights $(U_k,V_k)$ from the corresponding part
of Theorem~\ref{thm:main} and define their coordinate lifts
by \eqref{eq:cylinder-main}. The lifted weights inherit the
boundedness and positive lower bounds of $U_k,V_k$.
By \eqref{eq:cylinder-du}--\eqref{eq:riesz-transfer},
the bounds \eqref{eq:main-bounds} and \eqref{eq:dual-bounds}
yield \eqref{eq:riesz-forward} and \eqref{eq:riesz-reverse},
respectively. The same identities and the divergence in
\eqref{eq:diverging-ratio}, or its counterpart obtained from
\eqref{eq:dual-bounds}, give
\begin{equation}\label{eq:riesz-divergence}
 \frac{\mathcal N_{p,j}^{(d)}(\widetilde U_k,\widetilde V_k)}
 {\Du_{p,A,\beta}(\widetilde U_k,\widetilde V_k)
  +\Dv_{p,B,\gamma}(\widetilde U_k,\widetilde V_k)}
 \longrightarrow\infty.
\end{equation}
Thus \eqref{eq:riesz-target} fails in both cases.
\end{proof}

For a $1/2$-sparse family $\mathcal S$ of cubes in a dyadic
grid on $\R^d$, use the same notation
\[
 \Lambda_{\mathcal S}(F,G)
 =\sum_{Q\in\mathcal S}\mean{|F|}{Q}\mean{|G|}{Q}|Q|,
\]
with sparsity defined as in Section~\ref{sec:prelim}.
The cube version of Theorem~\ref{thm:Li} and sparse domination
of $R_j$ give \eqref{eq:riesz-target} when $\beta>1/p'$ and
$\gamma>1/p$.
Conversely, a uniform quotient estimate for cube sparse forms
would imply \eqref{eq:riesz-target} by sparse domination.
Theorem~\ref{thm:riesz} therefore rules out such an estimate
when $\beta<1/p'$ or $\gamma<1/p$.

\section*{Acknowledgements}

I would like to express my sincere gratitude to my Ph.D.
advisor, Professor Kangwei Li, for suggesting this problem,
for a key observation that was instrumental in the proof,
and for his generous guidance and encouragement.
This paper will form part of my Ph.D. dissertation.

\section*{Declaration of AI use}

During the course of this research, the author used OpenAI's
GPT-6 Astra model to assist in identifying the construction
of the counterexample and in checking the mathematical rigor
of the arguments. The author's contributions include
formulating the phenomenon exhibited by the counterexample
in precise mathematical terms and deriving further results
from the construction. The author takes full responsibility
for the mathematical content of this paper.

\bibliographystyle{plain}
\bibliography{ams.bib}
\end{document}